\documentclass[11pt]{article}
\usepackage[T1]{fontenc}
\usepackage{lmodern}
\usepackage{comment}
\usepackage[letterpaper,top=.93in,bottom=.94in,left=1.05in,right=1.05in]{geometry}
\usepackage{amsmath,amssymb,amsthm}
\usepackage[expansion=false]{microtype}
\usepackage{needspace}
\usepackage{tikz}
\usepackage{xcolor}
\usetikzlibrary{arrows.meta,backgrounds,calc,fit,positioning}
\usepackage{hyperref}
\hypersetup{hidelinks,pdftitle={Counting labelled copies of tight trees}}
\newtheorem{theorem}{Theorem}
\newtheorem{claim}{Claim}
\newtheorem{conjecture}{Conjecture}
\newcommand{\NN}{\mathbb Z_{\ge 0}}
\newcommand{\card}[1]{\lvert #1\rvert}
\newcommand{\pos}[1]{\bigl(#1\bigr)_+}
\allowdisplaybreaks[1]

\global\long\def\dm#1{\textcolor{magenta}{\textbf{[DM:} #1\textbf{]}}}
\title{Counting labelled copies of tight trees}

\author{
    Peiru Kuang\thanks{School of Mathematical Sciences,
    Shanghai Jiao Tong University, Shanghai 200240, China.
    Email: \texttt{peiru\_k@sjtu.edu.cn}.}
    \and
    Dhruv Mubayi\thanks{Department of Mathematics, Statistics,
    and Computer Science, University of Illinois Chicago,
    Chicago, IL 60607, USA.
    Email: \texttt{mubayi@uic.edu}.}
    \and
    Yan Wang\thanks{School of Mathematical Sciences,
    Shanghai Jiao Tong University, Shanghai 200240, China.
    Email: \texttt{yan.w@sjtu.edu.cn}.}
}

\date{}

\begin{document}
\maketitle
\begin{abstract}
Let $n\ge r\ge 2$ and $d\ge t-1\ge 0$. Let $T$ be an $r$-uniform tight tree with $t$ edges and let $H$ be an $n$-vertex $r$-uniform hypergraph with at least $\frac{d}{r}\binom{n}{r-1}$ edges. We prove that $H$ contains at least $(r-1)!\binom{n}{r-1}(d)_t$ labelled copies of $T$, where $(d)_t=d(d-1)\cdots(d-t+1)$. This is tight, and settles a  conjecture of the second author and Verstra\"ete that strengthens Kalai's conjecture. The latter, recently settled by the second author  and Verstra\"ete, generalizes the Erd\H{o}s--S\'os conjecture to tight trees in uniform hypergraphs.
In particular, our argument gives a new proof of the Erd\H{o}s--S\'os conjecture without induction on the number of edges of the tree.
\end{abstract}

\section{Introduction}\label{sec:intro}

Throughout this paper, all hypergraphs are finite and simple. An $r$-uniform hypergraph, or \emph{$r$-graph}, is a hypergraph in which every edge has size $r$. A central problem in extremal graph theory is to determine the maximum number of edges in an $n$-vertex $r$-graph containing no copy of a given $r$-graph $F$. This maximum is called the \emph{Tur\'an number} of $F$ and is denoted by $\operatorname{ex}(n,F)$.

In the graph case, the classical theorem of Tur\'an~\cite{turan} determines $\operatorname{ex}(n,K_s)$ exactly for every $s\ge 2$. The celebrated Erd\H{o}s--Stone--Simonovits theorem~\cite{erdos-simonovits-limit,erdos-stone} extends this result asymptotically to all non-bipartite graphs. More precisely, for every fixed graph $F$ with at least one edge,
\[
    \operatorname{ex}(n,F)=\left(1-\frac{1}{\chi(F)-1}+o(1)\right)\binom{n}{2},
\]
where $\chi(F)$ denotes the chromatic number of $F$. For bipartite graphs $F$, however, this gives only $\operatorname{ex}(n,F)=o(n^2)$, and even determining the order of magnitude of $\operatorname{ex}(n,F)$ remains a challenging problem in general (see the survey of F\"uredi and Simonovits~\cite{furedi-simonovits}). 

Among bipartite graphs, trees have long been of particular interest. For the path $P_{t+1}$ with $t$ edges, Erd\H{o}s and Gallai~\cite{erdos-gallai} proved that $\operatorname{ex}(n,P_{t+1})\le (t-1)n/2$. A greedy embedding argument gives the weaker bound $\operatorname{ex}(n,T)\le (t-1)n$ for every tree $T$ with $t$ edges. Erd\H{o}s and S\'os~\cite{erdos1964} conjectured that the Erd\H{o}s--Gallai bound holds for every tree with $t$ edges.

\begin{conjecture}[Erd\H{o}s--S\'os~\cite{erdos1964}]\label{conj:erdos-sos}
Every $n$-vertex graph with more than $\frac{(t-1)n}{2}$ edges contains every tree with $t$ edges.
\end{conjecture}

Conjecture~\ref{conj:erdos-sos} was recently settled by a permutation argument discovered by GPT-6 Astra and described by Adamczewski and Bloom~\cite[Appendix~B.4]{adamczewski-bloom}. Simplified proofs were subsequently given by Riordan and Scott~\cite{riordan-scott} and Frederickson~\cite{frederickson}. These two papers  are essentially adaptations of the original proof and use induction on the edges of the tree $T$. For earlier work on this conjecture, see~\cite{ajtai-komlos-simonovits-szemeredi,besomi-bounded,brandt-dobson,davoodi-et-al,mclennan,pokrovskiy-hyperstability,pokrovskiy-notes,reed-stein-nearly,reed-stein-dense,sacle-wozniak}.

For $r$-graphs $T$ and $H$, let $\operatorname{Emb}(T,H)$ denote the set of all injective homomorphisms from $T$ to $H$ and write $N_H(T)=|\operatorname{Emb}(T,H)|$ for the number of labelled copies. Let $T$ be a tree with $t$ edges and let $H$ be an $n$-vertex graph of average degree $d>t-1$. By Conjecture \ref{conj:erdos-sos}, $N_H(T)>0$. It is then natural to ask how large $N_H(T)$ must be. This question falls within the general framework of \emph{supersaturation} developed by Erd\H{o}s and Simonovits~\cite{erdos-simonovits-super}. For complete graphs, Reiher~\cite{reiher} determined the asymptotic minimum number of copies at any given edge density, resolving a conjecture of Lov\'asz and Simonovits~\cite{lovasz-simonovits}. For color-critical graphs $F$, the second author~\cite{mubayi-critical} obtained an asymptotically sharp lower bound when $m=\operatorname{ex}(n,F)+q$ and $1\le q<c_Fn$, where $c_F>0$ is a constant depending only on $F$.

For a real number $d$ and a positive integer $t$, write $(d)_t=d(d-1)\cdots(d-t+1)$. Suppose first that $H$ has minimum degree at least $d>t-1$. Embedding $T$ greedily from a fixed root gives $N_H(T)\ge n(d)_t$.
We are thus led to ask whether the same bound holds if $H$ has average degree $d$. For paths, Erd\H{o}s and Simonovits~\cite[Theorem~5]{erdos-simonovits} proved that $N_H(T)\ge (1-o(1))n(d)_t$ for fixed $t$ as the average degree $d$ tends to infinity. The second author and Verstra\"ete~\cite[Theorem~1]{mubayi-verstraete-counting} extended this result to arbitrary trees and improved the bound to $N_H(T)\ge (1-(4t)^5/d^2)n(d)_t$ for $d\ge t$. They further conjectured~\cite[Conjecture~2]{mubayi-verstraete-counting} that the error term could be removed whenever $d\ge d_0(t)$ for some $d_0(t)$ depending only on $t$. This conjecture was recently proved by Wilson~\cite[Theorem~1]{wilson}.
Moreover, the second author and Verstra\"ete~\cite[Section~2.2]{mubayi-verstraete-kalai} conjectured that one can in fact take $d_0(t)=t-1$. See also Wilson~\cite[Conjecture~1]{wilson}.

\begin{conjecture}[Mubayi--Verstra\"ete \cite{mubayi-verstraete-kalai}]\label{conj:tree-counting}
Let $T$ be a tree with $t\ge 1$ edges, and let $H$ be an $n$-vertex graph of average degree $d\ge t-1$. Then
\[
N_H(T)\ge n(d)_t.
\]
\end{conjecture}
Since $(d)_t>0$ whenever $d>t-1$, Conjecture~\ref{conj:tree-counting} implies Conjecture \ref{conj:erdos-sos}. Moreover, the bound is sharp whenever $d$ is an integer and $d+1$ divides $n$, as witnessed by the disjoint union of $n/(d+1)$ copies of $K_{d+1}$.

The problem of counting copies of trees has a direct analogue in uniform hypergraphs. The \emph{$(r-1)$-shadow} $\partial H$ of an $r$-graph $H$ is the family of all $(r-1)$-sets contained in at least one edge of $H$. An $r$-graph $T$ with $t\ge 1$ edges and no isolated vertices is a \emph{tight $r$-tree} if its edges have a \emph{tight ordering} $e_1,\ldots,e_t$ satisfying the following condition. For each $i>1$, there exist $y_i\in e_i\setminus\bigcup_{j<i}e_j$ and a parent $p(i)<i$ such that $e_i\setminus\{y_i\}\subseteq e_{p(i)}$. Thus $|V(T)|=t+r-1$.

In 1984, Kalai (see~\cite[Conjecture~3.6]{frankl-furedi}) conjectured that $\operatorname{ex}(n,T)\le \frac{t-1}{r}\binom{n}{r-1}$ for every tight $r$-tree $T$ with $t$ edges. F\"uredi, Jiang, Kostochka, Mubayi and Verstra\"ete~\cite[Corollary~2.7]{furedi-et-al-trunk} showed that Kalai's conjecture is equivalent to the following bound in terms of the $(r-1)$-shadow $\partial H$ of $H$. This was recently proved in~\cite{mubayi-verstraete-kalai}.

\begin{theorem}[Kalai's conjecture, Mubayi--Verstra\"ete~\cite{mubayi-verstraete-kalai}]\label{thm:kalai}
Let $T$ be a tight $r$-tree with $t\ge 1$ edges, where $r\ge 2$. If an $n$-vertex $r$-graph $H$ contains no copy of $T$, then
\[
    |E(H)|\le \frac{t-1}{r}|\partial H|
    \le \frac{t-1}{r}\binom{n}{r-1}.
\]
\end{theorem}

For earlier work on Kalai's conjecture, see~\cite{frankl-furedi,furedi-et-al-trunk}.
By Keevash's existence theorem for designs~\cite{keevash}, both inequalities in Theorem~\ref{thm:kalai} are sharp for infinitely many $n$. Indeed, for such $n$ we can choose blocks of size $t+r-2$ so that every $(r-1)$-set lies in exactly one block. The union of the complete $r$-graphs on these blocks has exactly $\frac{t-1}{r}\binom{n}{r-1}$ edges and contains no copy of $T$, since any such copy would have to lie in a single block.

Let $H$ be an $n$-vertex $r$-graph with $n\ge r$. Fix a tight ordering $e_1,\ldots,e_t$ of a tight $r$-tree $T$. Suppose first that every $(r-1)$-set of $H$ has degree at least $d$, where $d\ge t-1$ is an integer. There are $(r-1)!\binom{n}{r-1}$ ways to embed a fixed $(r-1)$-subset of $e_1$. When we embed $e_i$, exactly $i-1$ previously used vertices lie outside the prescribed $(r-1)$-set. Hence there are at least $d-i+1$ choices for the new vertex. Each initial embedding therefore extends to at least $(d)_t$ labelled copies of $T$, giving $N_H(T)\ge (r-1)!\binom{n}{r-1}(d)_t$. The second author  and Verstra\"ete \cite{mubayi-verstraete-kalai} also conjectured that the same bound holds under the weaker assumption that the average $(r-1)$-degree of $H$ is at least $d$.

\begin{conjecture}[Mubayi--Verstra\"ete~{\cite[Conjecture~2]{mubayi-verstraete-kalai}}]\label{conj:mubayi-verstraete}
Let \(n\ge r\ge2\), let \(T\) be a tight \(r\)-tree with \(t\ge1\) edges, and let \(d\ge t-1\). If an \(n\)-vertex \(r\)-graph \(H\) has at least \(\frac{d}{r}\binom{n}{r-1}\) edges, then
\[
    N_H(T)\ge (r-1)!\binom{n}{r-1}(d)_t.
\]
\end{conjecture}

We prove Conjecture~\ref{conj:mubayi-verstraete} and obtain the linear interpolation of the conjectured bound between consecutive integers. For \(d\ge t-1\), let \(m=\lfloor d\rfloor\), \(\theta=d-m\) and \(L_t(d)=(1-\theta)(m)_t+\theta(m+1)_t\).

\begin{figure}[htbp]
\centering
\resizebox{0.8\linewidth}{!}{%
\begin{tikzpicture}[
    statement/.style={
        draw=black!65,
        line width=.5pt,
        rounded corners=2pt,
        minimum width=6.2cm,
        minimum height=1.88cm,
        inner xsep=4pt,
        inner ysep=4pt,
        align=center,
        font=\small
    },
    implication/.style={
        -{Stealth[length=6.5pt,width=4.7pt]},
        line width=.63pt,
        shorten <=4pt,
        shorten >=4pt
    },
    reason/.style={
        font=\small,
        inner sep=2.7pt
    }
]

% Theorem 2
\node[statement] (main) at (0,0) {
    \strut\textbf{Theorem~\ref{thm:main}}\\[4pt]
    $\displaystyle N_H(T)\ge (r-1)!\binom{n}{r-1}L_t(d)$
};

% Kalai's conjecture
\node[statement] (kalai) at (9.65,0) {
    \strut\textbf{Kalai's conjecture}\\[4pt]
    $\displaystyle \operatorname{ex}(n,T)\le
    \frac{t-1}{r}\binom{n}{r-1}$
};

% Conjecture 2
\node[statement] (count) at (0,-3.23) {
    \strut\textbf{Conjecture~\ref{conj:tree-counting}}
    (tree counting)\\[4pt]
    $\displaystyle\vphantom{\frac{t-1}{2}}N_H(T)\ge n(d)_t$
};

% Conjecture 1
\node[statement] (es) at (9.65,-3.23) {
    \strut\textbf{Conjecture~\ref{conj:erdos-sos}}
    (Erd\H{o}s--S\'os)\\[4pt]
    $\displaystyle \operatorname{ex}(n,T)\le \frac{t-1}{2}n$
};

% Horizontal arrows
\draw[implication] (main.east)
    -- node[reason,above] {$L_t(d)>0$}
       node[reason,below] {for $d>t-1$}
    (kalai.west);

\draw[implication] (count.east)
    -- node[reason,above] {$(d)_t>0$}
       node[reason,below] {for $d>t-1$}
    (es.west);

% Vertical arrows
\draw[implication] (main.south)
    -- node[reason,left] {$r=2$}
       node[reason,right] {$L_t(d)\ge(d)_t$}
    (count.north);

\draw[implication] (kalai.south)
    -- node[reason,left] {$r=2$}
    (es.north);

\end{tikzpicture}%
}
\caption{The relationships among Theorem~\ref{thm:main}, Theorem \ref{thm:kalai} and Conjectures~\ref{conj:erdos-sos} and~\ref{conj:tree-counting}.}
\label{fig:tree-implications}
\end{figure}
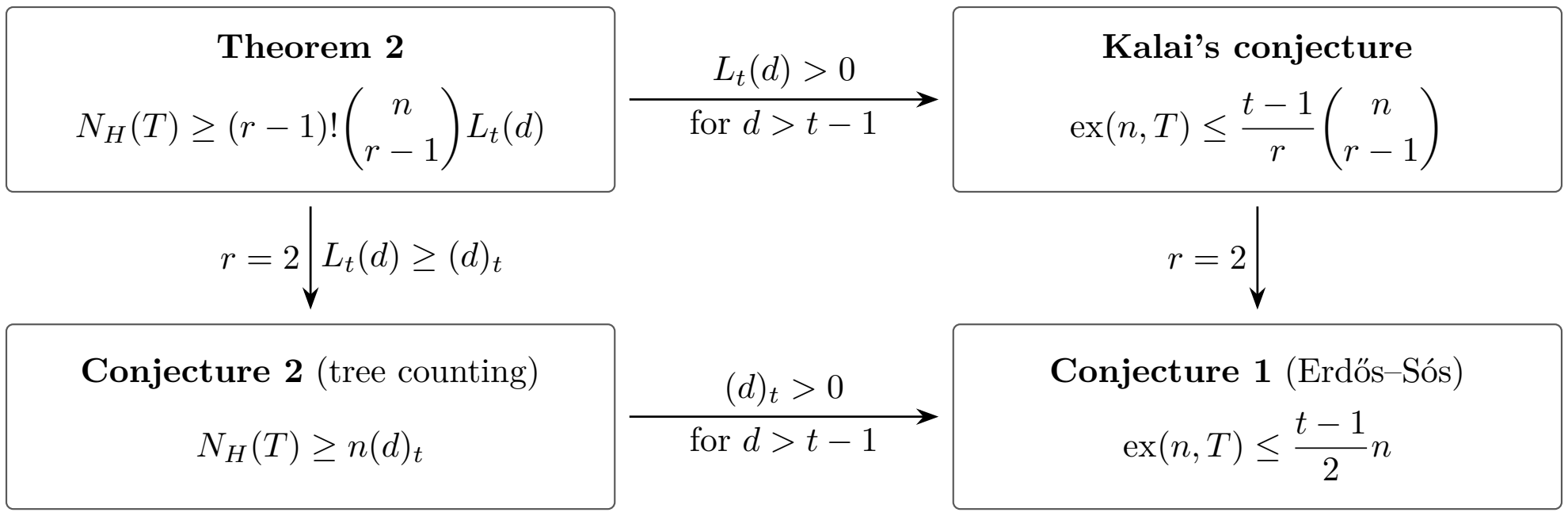

\begin{theorem}\label{thm:main}
Let \(n\ge r\ge2\), let \(T\) be a tight \(r\)-tree with \(t\ge1\) edges, and let \(H\) be an \(n\)-vertex \(r\)-graph of average \((r-1)\)-degree \(d\ge t-1\). Then
\begin{equation}\label{eq:main-count}
    N_H(T)\ge (r-1)!\binom{n}{r-1}L_t(d)\ge (r-1)!\binom{n}{r-1}(d)_t.
\end{equation}
\end{theorem}
In fact, we can prove the stronger shadow version
\[
    N_H(T)\ge (r-1)!|\partial H|L_t\left(\frac{r|E(H)|}{|\partial H|}\right),
\]
see Section~\ref{sec:concluding-remark} for details. 
Since \((d)_t\) is increasing on \([t-1,\infty)\), Theorem~\ref{thm:main} implies Conjecture~\ref{conj:mubayi-verstraete}. For \(t\ge2\), strict convexity of \((d)_t\) on this interval gives \(L_t(d)>(d)_t\) whenever \(d\) is not an integer. On \([t-1,t]\) we have \(L_t(d)=t!(d-t+1)\), while \((d)_t\ge t!(d-t+1)\) for \(d\ge t\). Thus if \(H\) has \(\frac{t-1}{r}\binom n{r-1}+q\) edges, where \(q\ge0\), then \(N_H(T)\ge r!\,t!\,q\). In particular, for \(r=2\) we obtain \(N_H(T)\ge 2q\,t!\). Taking \(q>0\) recovers both Conjecture \ref{conj:erdos-sos} and Theorem \ref{thm:kalai}. The relationships among Theorem~\ref{thm:main}, Kalai's conjecture and Conjectures~\ref{conj:erdos-sos} and~\ref{conj:tree-counting} are illustrated in Figure~\ref{fig:tree-implications}.

\paragraph{Tightness of Theorem \ref{thm:main}.}
We first consider the graph case to illustrate why linear interpolation arises in Theorem~\ref{thm:main}. Take disjoint cliques of orders \(m+1\) and \(m+2\), with a proportion \(\theta\) of the vertices in the larger cliques. The average degree is \(m+\theta\), and counting copies in each component gives exactly \(nL_t(m+\theta)\) labelled copies of every \(t\)-edge tree. Thus for each rational \(d\ge t-1\) the bound is attained for infinitely many \(n\).

For integers $1\le s\le k\le v$, a \emph{Steiner system} $S(s,k,v)$ is a collection of $k$-subsets, called \emph{blocks}, of a $v$-element set such that every $s$-subset is contained in exactly one block. Clearly, an $S(s,k,v)$ has exactly $\binom{v}{s}/\binom{k}{s}$ blocks.
For $r\ge3$, the bound is also tight for every rational $d=m+\theta\ge t-1$, where $m=\lfloor d\rfloor$ and $\theta=a/b$. Let $s=r-1$. By Keevash's theorem~\cite{keevash}, we may choose a sufficiently large integer $q$ such that both $S(s,m+s,q)$ and $S(s,m+s+1,q)$ exist. Moreover, for infinitely many $n$, there exists a Steiner system $S(s,q,n)$ whose number of blocks is divisible by $b$. Indeed, it suffices to take sufficiently large $q$ and $n$ satisfying $q\equiv s-1\pmod{(m+s+1)!}$ and $n\equiv s-1\pmod{bq!}$, respectively.

Choose a proportion $\theta$ of the blocks of $S(s,q,n)$ and replace each of them by a copy of $S(s,m+s+1,q)$, and each remaining block by a copy of $S(s,m+s,q)$. Let $H$ be the union of the complete $r$-graphs on the resulting blocks. Every $s$-set lies in exactly one such block, and a proportion $\theta$ of the $s$-sets have degree $m+1$, while the others have degree $m$. Thus $H$ has average $s$-degree $d$. Since every copy of $T$ lies entirely within a single block, we have
\[
    N_H(T)=(r-1)!\binom{n}{r-1}\big((1-\theta)(m)_t+\theta(m+1)_t\big)
    =(r-1)!\binom{n}{r-1}L_t(d).
\]

\subsection{Proof sketch}

Our starting point is the permutation argument for the Erd\H{o}s--S\'os~\cite{adamczewski-bloom} and Kalai conjectures~\cite{mubayi-verstraete-kalai}. We consider the $dn!$ pairs $(\pi,x)$, where $\pi$ is a permutation of $V(H)$ and its first $r-1$ entries together with $x$ form an edge of $H$.

Given a pair $(\pi,x)$ and a vector $\mathbf{k}=(k_1,\ldots,k_{t-1})$ of nonnegative integers, we attempt to embed $T$ in $H$ by choosing vertices according to their positions in $\pi$, as specified by $\mathbf{k}$. Let $C_{\mathbf{k}}$ be the set of pairs for which this procedure produces an embedding of $T$.

The main step of the proof is to bound the number of pairs outside $C_{\mathbf{k}}$. We partition these pairs into at most $\sum_{i=1}^{t-1}(k_i+1)$ classes. We then construct an injection from each class into the set of permutations of $V(H)$, showing that each class has size at most $n!$. Hence
\[
    |C_{\mathbf{k}}|\ge n!\left(d-t+1-\sum_{i=1}^{t-1}k_i\right)_+,
\]
where $x_+=\max\{x,0\}$.

Next, we show that for each embedding of $T$ in $H$, there are exactly $(n-r+1)!/t!$ triples $(\mathbf{k},\pi,x)$ that produce this embedding. Counting the triples $(\mathbf{k},\pi,x)$ with $(\pi,x)\in C_{\mathbf{k}}$ in two ways, we obtain
\[
    \sum_{\mathbf{k}}|C_{\mathbf{k}}|
    =\frac{(n-r+1)!}{t!}N_H(T).
\]
Combining the above, we obtain
\[
\begin{aligned}
    N_H(T)
    &\ge (r-1)!\binom{n}{r-1}t!
    \sum_{\mathbf{k}}\left(d-t+1-\sum_{i=1}^{t-1}k_i\right)_+\\
    &=(r-1)!\binom{n}{r-1}L_t(d)\\
    &\ge (r-1)!\binom{n}{r-1}(d)_t.
\end{aligned}
\]
For integer $d$, the equality follows by counting $t$-subsets of $\{1,\ldots,d\}$ according to the gaps between consecutive elements. The general case follows by linear interpolation. The last inequality follows from the convexity of $(d)_t$ on $[t-1,\infty)$. We present the proof for graphs in Section~\ref{sec:graphs} and extend it to tight trees in uniform hypergraphs in Section~\ref{sec:hypergraphs}.

\paragraph{Notation.}
Let $H$ be an $n$-vertex $r$-graph with $n\ge r$. For an $(r-1)$-set $F\subseteq V(H)$, write $N_H(F)=\{v\in V(H)\setminus F:F\cup\{v\}\in E(H)\}$ for its \emph{neighborhood} and $\deg_H(F)=|N_H(F)|$ for its \emph{degree}. When $r=2$, we abbreviate $N_H(\{v\})$ to $N_H(v)$. The \emph{average $(r-1)$-degree} of $H$ is $d=r|E(H)|/\binom{n}{r-1}$.

Let $\mathcal P$ denote the set of all permutations of $V(H)$. For a permutation $\pi\in\mathcal P$, write $u\prec_\pi v$ if $u$ precedes $v$ in $\pi$. For $a\prec_\pi b$, let $I_\pi(a,b)=\{v:a\prec_\pi v\prec_\pi b\}$ be the set of elements between $a$ and $b$ in the permutation $\pi$, and for $a\in V(H)$, let $U_\pi(a)=\{v:a\prec_\pi v\}$ be the set of all elements after $a$ in the permutation $\pi$. For a real number $x$, write $x_+=\max\{x,0\}$.

\section{A new proof of the Erd\H{o}s--S\'os conjecture}\label{sec:graphs}
We begin with the graph case \(r=2\) of Theorem~\ref{thm:main}, which yields a novel and non-inductive proof of Conjecture~\ref{conj:erdos-sos} and illustrates the main ideas of the proof for general \(r\).
\subsection{Proof of Theorem \ref{thm:main} for graphs}\label{subsec:graph-proof}

Let \(T\) be a tree with \(t\) edges and let \(H\) be an \(n\)-vertex graph of average degree \(d\ge t-1\). If \(t=1\), then \(N_H(T)=2\card{E(H)}=nd\). If \(d=t-1\), the right-hand side of \eqref{eq:main-count} is zero. Hence assume \(t\ge2\) and \(d>t-1\), so that $n\ge t+1=|V(T)|$.

\begin{figure}[htbp]
\centering
\begin{tikzpicture}[
    vertex/.style={circle,fill=black,inner sep=1.8pt},
    every node/.style={font=\small}
]
  \coordinate (y0) at (0,2.4);
  \coordinate (y1) at (-1.5,1.2);
  \coordinate (y2) at (-2.5,0);
  \coordinate (y3) at (1.5,1.2);
  \coordinate (y4) at (-0.5,0);
  \coordinate (y5) at (0.5,0);
  \coordinate (y6) at (2.5,0);

  \draw (y0)--node[above left] {$e_1$} (y1);
  \draw (y1)--node[left] {$e_2$} (y2);
  \draw (y0)--node[above right] {$e_3$} (y3);
  \draw (y1)--node[right] {$e_4$} (y4);
  \draw[dashed] (y3)--node[left] {$e_5$} (y5);
  \draw[dashed] (y3)--node[right] {$e_6$} (y6);

  \foreach \i in {0,...,6}
    \node[vertex] at (y\i) {};

  \node[above] at (y0) {$y_0=p(y_1)=p(y_3)$};
  \node[left]  at (y1) {$y_1=p(y_2)=p(y_4)$};
  \node[right] at (y3) {$y_3=p(y_5)=p(y_6)$};

  \foreach \i in {2,4,5,6}
    \node[below] at (y\i) {$y_\i$};
\end{tikzpicture}
\caption{A tree rooted at $y_0$ with a tight ordering
$e_1,\ldots,e_6$, where $p(y_i)$ is the parent of $y_i$.
The solid edges form $T_4$.}
\label{fig:rooted-tree}
\end{figure}
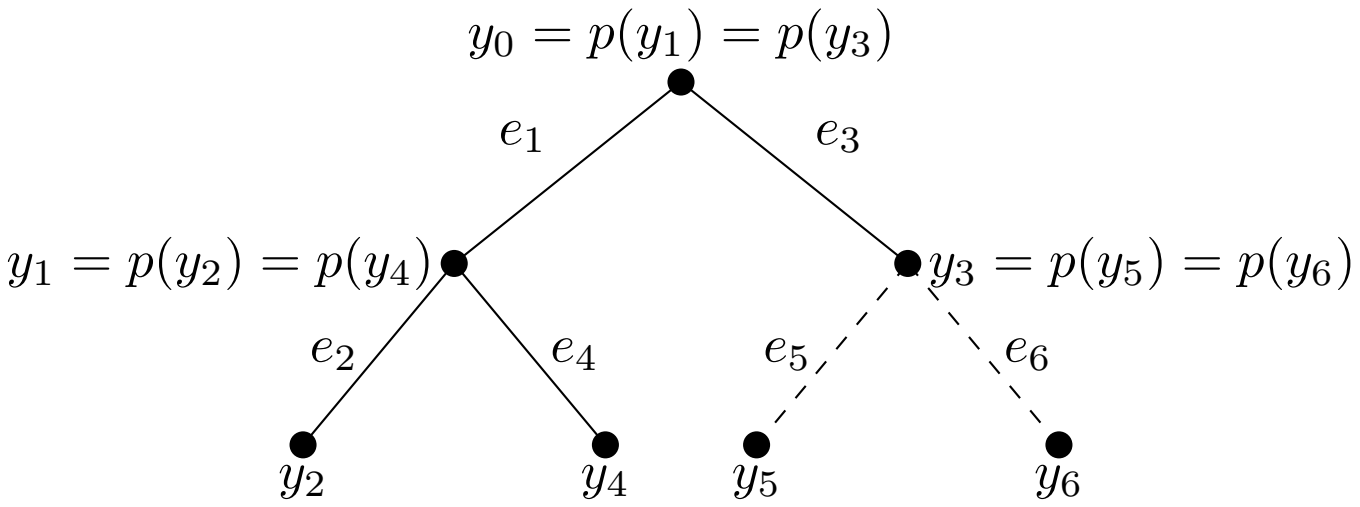

Fix a tight ordering $e_1,\ldots,e_t$ of $T$, and let $T_i$ be the subtree of $T$ with edge set $\{e_1,\ldots,e_i\}$. Write $e_1=\{y_0,y_1\}$ and root $T$ at $y_0$. For $2\le i\le t$, let $\{y_i\}=e_i\setminus V(T_{i-1})$. For $1\le i\le t$, write $e_i=\{p(y_i),y_i\}$, where $p(y_i)$ is the parent of $y_i$. See Figure~\ref{fig:rooted-tree}.

%\dm{here you could ask ai to draw a simple graph tree on about 7 vertices and label the vertices and edges showing the notation above?}

Let \(\Omega=\{(\pi,x):\pi=(v_1,\ldots,v_n)\in\mathcal P,\ x\in N_H(v_1)\}\). There are $2\card{E(H)}$ choices for $(v_1,x)$ and $(n-1)!$ choices for the remaining entries. Hence
\begin{equation}\label{eq:graph-omega}
    \card{\Omega}=2\card{E(H)}(n-1)!=dn!.
\end{equation}
Fix \(\mathbf k=(k_1,\ldots,k_{t-1})\in\NN^{t-1}\). For each \((\pi,x)\in\Omega\), let $\ell_{\mathbf{k},\pi,x}$ 
%\dm{ should we say $\ell = \ell_{\mathbf k,\pi,x}$ ? then we can use this below in my comment too} 
be the largest \(j\in\{1,\ldots,t\}\) for which there is a partial embedding \(\psi:T_j\to H\) satisfying the following conditions.
\begin{itemize}
    \item[(i)] \(\psi(y_0)=v_1\) and \(\psi(y_1)=x\);
    \item[(ii)] \(\psi(y_1)\prec_\pi\cdots\prec_\pi\psi(y_j)\);
    \item[(iii)] For every \(1\le i<j\),
    \begin{equation}\label{eq:graph-rank}
        \card{N_H(\psi(p(y_{i+1})))\cap I_\pi(\psi(y_i),\psi(y_{i+1}))}=k_i.
    \end{equation}
\end{itemize}
Condition (\ref{eq:graph-rank}) says that once we have embedded $y_i$ as $\psi(y_i)$ we embed $y_{i+1}$ to the $(k_i+1)$st vertex after $\psi(y_i)$ in $\pi$ among all the potential images of $y_{i+1}$, as these are precisely the elements of $N_H(\psi(p(y_{i+1})))$.

Note that the partial embedding of \(T_1\) exists since \(x\in N_H(v_1)\). Thus $\ell_{\mathbf{k},\pi,x}$ is well defined. Write $\ell=\ell_{\mathbf{k},\pi,x}$ and let $\phi_{\mathbf{k},\pi,x}\colon T_\ell\to H$ be an embedding satisfying (i)--(iii). This embedding is unique since (i) fixes the images of $y_0$ and $y_1$, and (ii) and (iii) determine the images of the remaining vertices in succession.
%\dm{is it obvious that it is unique? can we write a sentence explaining why it is unique}.

Let $C_{\mathbf{k}}=\{(\pi,x)\in\Omega:\ell_{\mathbf{k},\pi,x}=t\}$ 
%\dm{ this is a bit strange as there is no $k$ in the set -- maybe the $\ell$ should have some subscript $k$} 
and, for each $\phi\in\operatorname{Emb}(T,H)$, let $C_{\mathbf k,\phi}=\{(\pi,x)\in C_{\mathbf k}:\phi_{\mathbf k,\pi,x}=\phi\}$. By the uniqueness of $\phi_{\mathbf{k},\pi,x}$, we have $C_{\mathbf{k}}=\bigsqcup_{\phi\in\operatorname{Emb}(T,H)}C_{\mathbf{k},\phi}$. For \(1\le i<t\) and \(0\le j\le k_i\), define
\begin{equation}\label{eq:graph-S}
    S_{i,j}=\Bigl\{(\pi,x)\in\Omega:\ell_{\mathbf{k},\pi,x}=i,\ 
    \card{N_H\bigl(\phi_{\mathbf{k},\pi,x}(p(y_{i+1}))\bigr)
    \cap U_\pi\bigl(\phi_{\mathbf{k},\pi,x}(y_i)\bigr)}=j\Bigr\}.
\end{equation}
%\begin{equation}\label{eq:graph-S}
  %  S_{i,j}=\Bigl\{(\pi,x)\in\Omega:\ell=i,\  \card{N_H\bigl(\phi_{\mathbf k,\pi,x}(p(y_{i+1}))\bigr)\cap U_\pi\bigl(\phi_{\mathbf k,\pi,x}(y_i)\bigr)}=j\Bigr\}.
%\end{equation} 
Suppose $\ell_{\mathbf{k},\pi,x}<t$. Write $\ell=\ell_{\mathbf{k},\pi,x}$ and $\phi=\phi_{\mathbf{k},\pi,x}$, and let $j$ be the number of neighbors of $\phi(p(y_{\ell+1}))$ after $\phi(y_\ell)$ in $\pi$. If $j>k_\ell$, the $(k_\ell+1)$-th such neighbor would extend $\phi$ to $T_{\ell+1}$, a contradiction to the choice of $\ell$. Thus $0\le j\le k_\ell$ and $(\pi,x)\in S_{\ell,j}$ by \eqref{eq:graph-S}. Since $\ell$ and $j$ are uniquely determined by $(\pi,x)$ for fixed $\mathbf{k}$, we obtain the disjoint union
\begin{equation}\label{eq:graph-partition}
    \Omega=C_{\mathbf{k}}\;\sqcup\;
    \bigsqcup_{i=1}^{t-1}\bigsqcup_{j=0}^{k_i} S_{i,j}.
\end{equation}

\begin{claim}\label{clm:graph-C-lower}
For every vector \(\mathbf k\),
\begin{equation}\label{eq:graph-success-lower}
    \card{C_{\mathbf k}}\ge n!\pos{d-t+1-\sum_{i=1}^{t-1}k_i}.
\end{equation}
\end{claim}

To prove Claim \ref{clm:graph-C-lower}, we shall use the following bound on \(|S_{\ell,s}|\). This is the most complicated  part of the entire argument. See Section~\ref{subsec:graph-example} for an illustration of the injection within the proof.

\begin{claim}\label{clm:graph-injection}
For every \(1\le\ell<t\) and \(0\le s\le k_\ell\), there is an injection \(f_{\ell,s}:S_{\ell,s}\to\mathcal P\). So, \(\card{S_{\ell,s}}\le n!\).
\end{claim}

\begin{proof}[Proof of Claim \ref{clm:graph-injection}]
Fix \(\ell,s\) and \((\pi,x)\in S_{\ell,s}\), and write \(\phi=\phi_{\mathbf k,\pi,x}\). Write
\begin{equation}\label{eq:graph-original}
    \pi=(\phi(y_0),A_0,\phi(y_1),A_1,\ldots,\phi(y_\ell),A_\ell).
\end{equation}
Here \(A_0\) is the ordered list of elements of $\pi$ between \(\phi(y_0)\) and \(\phi(y_1)\), \(A_i\) is the ordered list of elements of $\pi$ between \(\phi(y_i)\) and \(\phi(y_{i+1})\) for \(1\le i<\ell\), and \(A_\ell\) is the suffix after \(\phi(y_\ell)\). By \eqref{eq:graph-rank}, each \(A_i\) for \(1\le i<\ell\) contains exactly \(k_i\) neighbors of \(\phi(p(y_{i+1}))\). By \eqref{eq:graph-S}, \(A_\ell\) contains exactly \(s\) neighbors of \(\phi(p(y_{\ell+1}))\).

Root \(T_\ell\) at \(q=p(y_{\ell+1})\). Let \(z_1,\ldots,z_\ell\) be its nonroot vertices in the order of increasing distance from \(q\), breaking ties by the original index of their edge to their new parent. Let $p'(z_h)$ denote the parent of $z_h$ in $T_\ell$ rooted at $q$. Then $p'(z_1)=q$ and $p'(z_h)\in\{q,z_1,\ldots,z_{h-1}\}$ for $2\le h\le\ell$.

Since $p(y_1)=y_0$ and $p'(z_1)=q$, for every $v\in V(T_\ell)$ we have
\[
    |\{1\le i<\ell:p(y_{i+1})=v\}|
    =|\{2\le h\le\ell:p'(z_h)=v\}|
    =\deg_{T_\ell}(v)-1.
\]
Thus, for $h=2,\ldots,\ell$, we may successively choose $i_h$ to be the smallest unused index $1\le i<\ell$ satisfying $p(y_{i+1})=p'(z_h)$. 

Define \(f_{\ell,s}\colon S_{\ell,s}\to\mathcal P\) by \(f_{\ell,s}(\pi,x)=\sigma\), where
\begin{equation}\label{eq:graph-encoded}
    \sigma=(\phi(q),A_\ell,\phi(z_1),A_{i_2},\phi(z_2),\ldots,A_{i_\ell},\phi(z_\ell),A_0).
\end{equation}
%For \(\ell=1\), there are no indices \(i_h\) and \(\sigma=(\phi(q),A_1,\phi(z_1),A_0)\).
Since $V(T_\ell)=\{q,z_1,\ldots,z_\ell\}$ and each of the blocks $A_0,\ldots,A_\ell$ appears exactly once in $\sigma$, we have $\sigma\in\mathcal P$.

It remains to show that, for fixed $\mathbf k$, $\ell$ and $s$, the permutation $\sigma$ uniquely determines $(\pi,x)$. The first entry of $\sigma$ is $\phi(q)$. Since $A_\ell$ contains exactly $s$ neighbors of $\phi(q)$ and $\phi(z_1)\in N_H(\phi(q))$, the vertex $\phi(z_1)$ is the $(s+1)$-th neighbor of $\phi(q)$ in $\sigma$. This determines both $\phi(z_1)$ and $A_\ell$.
For $2\le h\le\ell$, suppose that $\phi(q),\phi(z_1),\ldots,\phi(z_{h-1})$ have been determined. Since $p'(z_h)\in\{q,z_1,\ldots,z_{h-1}\}$, we know $\phi(p'(z_h))$. As $p'(z_h)=p(y_{i_h+1})$, the block $A_{i_h}$ contains exactly $k_{i_h}$ neighbors of $\phi(p'(z_h))$. Thus $\phi(z_h)$ is the $(k_{i_h}+1)$-th neighbor of $\phi(p'(z_h))$ after $\phi(z_{h-1})$ in $\sigma$, which determines both $\phi(z_h)$ and $A_{i_h}$.
Finally, $A_0$ consists of all entries following $\phi(z_\ell)$ in $\sigma$. Hence $\phi$ and $A_0,\ldots,A_\ell$ are uniquely determined, and so are $\pi$ by \eqref{eq:graph-original} and $x=\phi(y_1)$. This proves that $f_{\ell,s}$ is injective.
\end{proof}
Now we are ready to prove Claim~\ref{clm:graph-C-lower}.
\begin{proof}[Proof of Claim~\ref{clm:graph-C-lower}]
By Claim~\ref{clm:graph-injection}, we have \(\sum_{j=0}^{k_i}\card{S_{i,j}}\le n!(k_i+1)\) for each \(i\). Summing over \(i\) in \eqref{eq:graph-partition} gives \(\card{\Omega}-\card{C_{\mathbf k}}\le n!(t-1+\sum_i k_i)\). By \eqref{eq:graph-omega}, we obtain $\card{C_{\mathbf k}}\ge n!(d-t+1-\sum_{i=1}^{t-1}k_i)$. Since $\card{C_{\mathbf k}}\ge0$, taking the positive part of the right-hand side yields \eqref{eq:graph-success-lower}.
\end{proof}
To complete the proof of Theorem~\ref{thm:main} for graphs, we calculate $\sum_{\mathbf k}\card{C_{\mathbf k}}$. Fix $\phi\in\operatorname{Emb}(T,H)$ and let
\[
    \mathcal P_\phi=\bigl\{\pi=(v_1,\ldots,v_n)\in\mathcal P:
    v_1=\phi(y_0),\
    \phi(y_1)\prec_\pi\cdots\prec_\pi\phi(y_t)\bigr\}.
\]
By (i)--(iii), we have
\[
    \bigsqcup_{\mathbf k\in\NN^{t-1}}C_{\mathbf k,\phi}
    =\bigl\{(\pi,\phi(y_1)):\pi\in\mathcal P_\phi\bigr\}.
\]
Indeed, for each $\pi\in\mathcal P_\phi$, the vector $\mathbf k$ is uniquely determined by \eqref{eq:graph-rank}. Consequently,
\[
    \sum_{\mathbf k}\card{C_{\mathbf k,\phi}}
    =\card{\mathcal P_\phi}
    =\binom{n-1}{t}(n-1-t)!
    =\frac{(n-1)!}{t!}.
\]
Summing over all $\phi\in\operatorname{Emb}(T,H)$, we obtain
\begin{equation}\label{eq:graph-success-total}
    \sum_{\mathbf k}\card{C_{\mathbf k}}
    =\sum_{\phi\in\operatorname{Emb}(T,H)}
    \sum_{\mathbf k}\card{C_{\mathbf k,\phi}}
    =\frac{(n-1)!}{t!}N_H(T).
\end{equation}

We use the following identity, where $L_t(d)=(1-\theta)(m)_t+\theta(m+1)_t$ with $m=\lfloor d\rfloor$ and $\theta=d-m$.

\begin{claim}\label{clm:gap-sum}
For every real \(d\ge t-1\),
\begin{equation}\label{eq:gap-sum}
    t!\sum_{\mathbf k\in\NN^{t-1}}\pos{d-t+1-\sum_{i=1}^{t-1}k_i}=L_t(d).
\end{equation}
\end{claim}

\begin{proof}
Suppose first that $d$ is an integer. We count the number of ways to choose $t$ distinct elements from $\{1,\ldots,d\}$ in two ways. On the one hand, there are $\binom{d}{t}$ such choices. On the other hand, write the chosen elements in increasing order as $a_1<\cdots<a_t$ and set $k_i=a_{i+1}-a_i-1$ for $1\le i<t$. For fixed $\mathbf k$, the choice of $a_1$ uniquely determines $a_2,\ldots,a_t$. Since $a_t=a_1+t-1+\sum_{i=1}^{t-1}k_i\le d$, there are exactly $\pos{d-t+1-\sum_{i=1}^{t-1}k_i}$ choices for $a_1$. Hence
\[
    \binom{d}{t}
    =\sum_{\mathbf k\in\NN^{t-1}}
    \pos{d-t+1-\sum_{i=1}^{t-1}k_i}.
\]
Multiplying both sides by $t!$ gives \eqref{eq:gap-sum}, since $t!\binom{d}{t}=(d)_t=L_t(d)$.

For non-integer $d$, let $m=\lfloor d\rfloor$ and $\theta=d-m$. Since each summand is affine on $[m,m+1]$, the integer case and linear interpolation yield $(1-\theta)(m)_t+\theta(m+1)_t=L_t(d)$, as required.
\end{proof}

Combining \eqref{eq:graph-success-lower}, \eqref{eq:graph-success-total} and \eqref{eq:gap-sum}, we obtain
\[
    N_H(T)=\frac{t!}{(n-1)!}\sum_{\mathbf k}\card{C_{\mathbf k}}
    \ge nt!\sum_{\mathbf k\in\NN^{t-1}}
    \pos{d-t+1-\sum_{i=1}^{t-1}k_i}
    =nL_t(d).
\]
Since $(d)_t=\prod_{j=0}^{t-1}(d-t+1+j)$ is a polynomial in $d-t+1$ with nonnegative coefficients, it is convex on $[t-1,\infty)$. Hence $L_t(d)\ge(d)_t$, completing the proof of Theorem~\ref{thm:main} for graphs.

\subsection{A graph example}
\label{subsec:graph-example}
We shall illustrate how to construct \(\sigma\) from \((\pi,x)\) and how to recover \((\pi,x)\) from \((\sigma,\ell,s)\) for a fixed vector \(\mathbf k\).

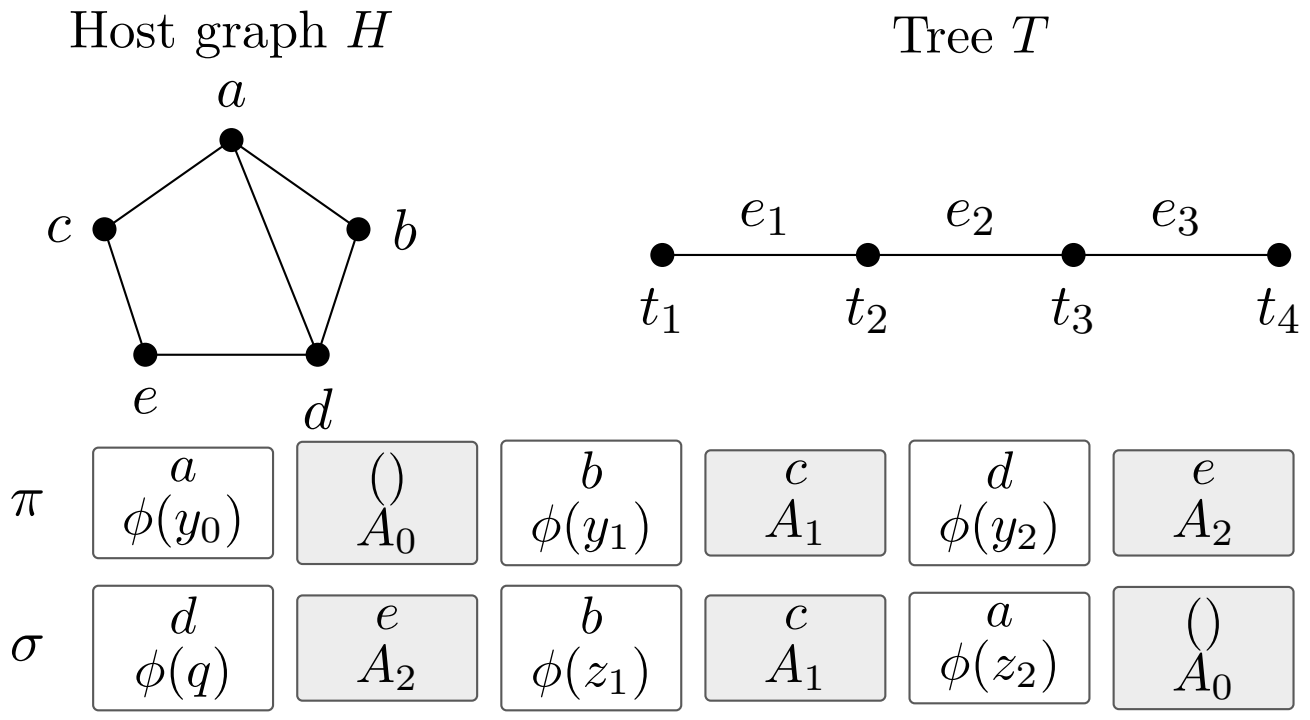
\begin{figure}[htbp]
\centering
\begin{tikzpicture}[
  vertex/.style={circle,fill=black,inner sep=1.6pt},
  entry/.style={draw=black!65,rounded corners=1pt,minimum width=1.19cm,minimum height=.66cm,align=center,inner sep=2pt,font=\small},
  block/.style={entry,fill=black!7},
  heading/.style={font=\small}
]
  \node[heading] at (1.8,4.06) {Host graph \(H\)};
  \coordinate (a) at (1.8,3.36);
  \coordinate (b) at (2.64,2.77);
  \coordinate (c) at (.96,2.77);
  \coordinate (d) at (2.37,1.94);
  \coordinate (e) at (1.23,1.94);
  \draw (a)--(b)--(d)--(e)--(c)--cycle (a)--(d);
  \foreach \v/\position in {a/above,b/right,c/left,d/below,e/below}
    \node[vertex,label={\position:$\v$}] at (\v) {};
  \node[heading] at (6.69,4.06) {Tree \(T\)};
  \foreach \i/\xpos in {1/4.65,2/6.01,3/7.37,4/8.73}
    \coordinate (t\i) at (\xpos,2.60);
  \foreach \i/\j in {1/2,2/3,3/4}
    \draw (t\i)--node[above] {$e_{\i}$} (t\j);
  \foreach \i in {1,2,3,4}
    \node[vertex,label=below:$t_{\i}$] at (t\i) {};
  \node at (.45,.96) {$\pi$};
  \node[entry] at (1.48,.96) {$a$\\[-2pt]$\phi(y_0)$};
  \node[block] at (2.83,.96) {$()$\\[-2pt]$A_0$};
  \node[entry] at (4.18,.96) {$b$\\[-2pt]$\phi(y_1)$};
  \node[block] at (5.53,.96) {$c$\\[-2pt]$A_1$};
  \node[entry] at (6.88,.96) {$d$\\[-2pt]$\phi(y_2)$};
  \node[block] at (8.23,.96) {$e$\\[-2pt]$A_2$};
  \node at (.45,0) {$\sigma$};
  \node[entry] at (1.48,0) {$d$\\[-2pt]$\phi(q)$};
  \node[block] at (2.83,0) {$e$\\[-2pt]$A_2$};
  \node[entry] at (4.18,0) {$b$\\[-2pt]$\phi(z_1)$};
  \node[block] at (5.53,0) {$c$\\[-2pt]$A_1$};
  \node[entry] at (6.88,0) {$a$\\[-2pt]$\phi(z_2)$};
  \node[block] at (8.23,0) {$()$\\[-2pt]$A_0$};
\end{tikzpicture}
\caption{The graph example. Shaded boxes are blocks of the permutation, and \(()\) denotes the empty block.}
\label{fig:graph-example}
\end{figure}

Let \(H\) be the graph on \(\{a,b,c,d,e\}\) with edges \(ab,ac,ad,bd,ce,de\). Let \(T=t_1t_2t_3t_4\) be the path with edges \(e_i=t_it_{i+1}\) for \(1\le i\le3\). Take the root \(y_0=t_1\) and the edge order \(e_1,e_2,e_3\), with \(p(y_i)=t_i\) and \(y_i=t_{i+1}\). Fix \(\mathbf{k}=(0,1)\). Figure~\ref{fig:graph-example} shows both permutations and their blocks.

\noindent\textbf{From \((\pi,x)\) to \((\sigma,\ell,s)\).} Take \(\pi=(a,b,c,d,e)\) and \(x=b\). Write \(\phi=\phi_{\mathbf{k},\pi,x}\). We have \(\phi(t_1)=a\) and \(\phi(t_2)=b\). The first neighbor of \(b\) after \(b\) in \(\pi\) is \(d\), so \(\phi(t_3)=d\). Only \(e\) follows \(d\), and it is a neighbor of \(d\). The second neighbor required for \(e_3\) is absent. Thus \((\pi,x)\in S_{2,1}\) and \((\ell,s)=(2,1)\), with \(A_0=()\), \(A_1=(c)\), and \(A_2=(e)\). Root the embedded path at \(q=p(y_3)=t_3\). The new edge order is \(e_2,e_1\), with \(z_1=t_2\) and \(z_2=t_1\). The new parent of \(z_2\) is \(p'(z_2)=t_2=p(y_2)\), so \(i_2=1\). This gives \(\sigma=(\phi(q),A_2,\phi(z_1),A_1,\phi(z_2),A_0)=(d,e,b,c,a)\).

\medskip

\noindent\textbf{From \((\sigma,\ell,s)\) to \((\pi,x)\).} Start from \(\sigma=(d,e,b,c,a)\) and \((\ell,s)=(2,1)\), with \(\mathbf{k}=(0,1)\) still fixed. The first entry gives \(\phi(t_3)=d\). The neighbors of \(d\) after $d$ occur in the order \(e,b,a\). The second is \(b\), so \(\phi(t_2)=b\) and the intervening block is \(A_2=(e)\). The new parent of \(z_2=t_1\) is \(p'(z_2)=t_2=p(y_2)\), so \(i_2=1\). After \(b\) the entries are \(c,a\), and \(N_H(b)=\{a,d\}\). Since \(k_1=0\), we take the first neighbor, namely \(a\). Thus \(\phi(t_1)=a\), \(A_1=(c)\), and the final block is \(A_0=()\). The original order gives \(\pi=(a,b,c,d,e)\) and \(x=\phi(y_1)=b\).

\section{Tight trees in uniform hypergraphs}\label{sec:hypergraphs}
The proof of Theorem~\ref{thm:main} for $r\ge 3$ follows the same lines as in Section~\ref{sec:graphs}, with the main difference being that the rerooting argument is applied to an auxiliary tree on the edges of $T$.
\subsection{Proof for \texorpdfstring{$r\geq 3$}{r >= 3}}\label{subsec:hyper-proof}

Let $T$ and $H$ be as in Theorem~\ref{thm:main}, with $r\geq 3$. If $t=1$, then $N_H(T)=r!|E(H)|=(r-1)!\binom{n}{r-1}d$. If $d=t-1$, then $L_t(d)=0$. We may therefore assume that $t\geq 2$ and $d>t-1$. As $d\leq n-r+1$, we have $n\geq t+r-1=|V(T)|$.

Fix a tight ordering $e_1,\ldots,e_t$ of $T$. Choose an $(r-1)$-set $F_1\subseteq e_1$ and write $e_1=F_1\cup\{y_1\}$. For $2\leq i\leq t$, let $y_i$ be the new vertex of $e_i$, set $F_i=e_i\setminus\{y_i\}$, and fix $p(i)<i$ such that $F_i\subseteq e_{p(i)}$. Write $U_\ell=\bigcup_{i=1}^{\ell}e_i=F_1\cup\{y_1,\ldots,y_\ell\}$. Fix an order on $V(T)$. 

For $\pi=(v_1,\ldots,v_n)\in\mathcal P$, write $P_\pi=\{v_1,\ldots,v_{r-1}\}$. Let $\Omega=\{(\pi,x):\pi\in\mathcal P,\ x\in N_H(P_\pi)\}$. Thus
\begin{equation}\label{eq:hyper-omega}
    \card{\Omega}=r!\card{E(H)}(n-r+1)!=dn!.
\end{equation}
Fix $\mathbf k=(k_1,\ldots,k_{t-1})\in\NN^{t-1}$. For each $(\pi,x)\in\Omega$, let $\ell_{\mathbf{k},\pi,x}$ be the largest $j\in\{1,\ldots,t\}$ for which there exists a partial embedding $\psi\colon U_j\to V(H)$ satisfying the following conditions.
\begin{itemize}
    \item[(i$'$)] $\psi(e_i)\in E(H)$ for $1\le i\le j$;
    \item[(ii$'$)] The first $r-1$ entries of $\pi$ form the block $\psi(F_1)$ in its prescribed order;
    \item[(iii$'$)] $\psi(y_1)=x$ and $\psi(y_1)\prec_\pi\cdots\prec_\pi\psi(y_j)$;
    \item[(iv$'$)] For $1\le i<j$, $\card{N_H(\psi(F_{i+1}))\cap I_\pi(\psi(y_i),\psi(y_{i+1}))}=k_i$.
\end{itemize}
Since $x\in N_H(P_\pi)$, (ii$'$) and~(iii$'$) determine a unique embedding of $e_1$. For $1\le i<j$, we have $F_{i+1}\subseteq U_i$. Thus, once $\psi$ is determined on $U_i$, (i$'$), (iii$'$) and~(iv$'$) force $\psi(y_{i+1})$ to be the $(k_i+1)$-th neighbor of $\psi(F_{i+1})$ after $\psi(y_i)$ in $\pi$. Hence $\ell_{\mathbf{k},\pi,x}$ is well defined. Writing $\ell=\ell_{\mathbf{k},\pi,x}$, we denote by $\phi_{\mathbf{k},\pi,x}\colon U_\ell\to V(H)$ the unique embedding satisfying (i$'$)--(iv$'$) with $j=\ell$.

%Let $C_{\mathbf k}=\{(\pi,x)\in\Omega:\ell=t\}$ and, for each $\phi\in\operatorname{Emb}(T,H)$, let $C_{\mathbf k,\phi}=\{(\pi,x)\in C_{\mathbf k}:\phi_{\mathbf k,\pi,x}=\phi\}$. Since $\phi_{\mathbf k,\pi,x}$ is uniquely determined by $(\pi,x)$ for fixed $\mathbf k$, we have $C_{\mathbf k}=\bigsqcup_{\phi\in\operatorname{Emb}(T,H)}C_{\mathbf k,\phi}$. For $1\le i<t$ and $0\le j\le k_i$, define
Let $C_{\mathbf{k}}=\{(\pi,x)\in\Omega:\ell_{\mathbf{k},\pi,x}=t\}$ and, for each $\phi\in\operatorname{Emb}(T,H)$, let $C_{\mathbf{k},\phi}=\{(\pi,x)\in C_{\mathbf{k}}:\phi_{\mathbf{k},\pi,x}=\phi\}$. By the uniqueness of $\phi_{\mathbf{k},\pi,x}$, we have $C_{\mathbf{k}}=\bigsqcup_{\phi\in\operatorname{Emb}(T,H)}C_{\mathbf{k},\phi}$. For $1\le i<t$ and $0\le j\le k_i$, define
\begin{equation}\label{eq:hyper-failure-set}
    S_{i,j}=\Bigl\{(\pi,x)\in\Omega:
    \ell_{\mathbf{k},\pi,x}=i,\ 
    \card{N_H\bigl(\phi_{\mathbf{k},\pi,x}(F_{i+1})\bigr)
    \cap U_\pi\bigl(\phi_{\mathbf{k},\pi,x}(y_i)\bigr)}=j\Bigr\}.
\end{equation}
%If $\ell<t$, write $\phi=\phi_{\mathbf k,\pi,x}$ and let $j=\card{N_H(\phi(F_{\ell+1}))\cap U_\pi(\phi(y_\ell))}$. By the maximality of $\ell$, we have $0\le j\le k_\ell$, and hence $(\pi,x)\in S_{\ell,j}$. Since $\ell$ and $j$ are uniquely determined by $(\pi,x)$ for fixed $\mathbf k$, we obtain the disjoint union
Suppose $\ell_{\mathbf{k},\pi,x}<t$. Write $\ell=\ell_{\mathbf{k},\pi,x}$ and $\phi=\phi_{\mathbf{k},\pi,x}$, and let $j=\card{N_H(\phi(F_{\ell+1}))\cap U_\pi(\phi(y_\ell))}$. By the maximality of $\ell$, we have $0\le j\le k_\ell$, and hence $(\pi,x)\in S_{\ell,j}$. Since $\ell$ and $j$ are uniquely determined by $(\pi,x)$ for fixed $\mathbf{k}$, we obtain the disjoint union
\begin{equation}\label{eq:hyper-partition}
    \Omega=C_{\mathbf{k}}\;\sqcup\;
    \bigsqcup_{i=1}^{t-1}\bigsqcup_{j=0}^{k_i}S_{i,j}.
\end{equation}

Fix $\ell,s$ and $(\pi,x)\in S_{\ell,s}$. Write $\phi=\phi_{\mathbf k,\pi,x}$ and $Q=F_{\ell+1}$. We may write
\begin{equation}\label{eq:hyper-original-permutation}
    \pi=(\phi(F_1),A_0,\phi(y_1),A_1,\ldots,\phi(y_\ell),A_\ell),
\end{equation}
where $A_0,\ldots,A_\ell$ are possibly empty blocks. By (iv$'$), $A_i$ contains exactly $k_i$ neighbors of $\phi(F_{i+1})$ for $1\le i<\ell$. By \eqref{eq:hyper-failure-set}, $A_\ell$ contains exactly $s$ neighbors of $\phi(Q)$.

Define an auxiliary tree $\mathcal T_\ell$ with vertex set $\{e_1,\ldots,e_\ell\}$ by joining $e_{i+1}$ to $e_{p(i+1)}$ with an edge labelled $i$ for each $1\le i<\ell$. Note that $e_{i+1}\cap e_{p(i+1)}=F_{i+1}$.

\begin{claim}\label{clm:hyper-rerooting}
There is a new tight ordering of \(e_1,\ldots,e_\ell\) starting with \(e_{p(\ell+1)}\).
\end{claim}

\begin{proof}[Proof of Claim \ref{clm:hyper-rerooting}]
For each \(v\in U_\ell\), let \(e_b\) be the first edge containing \(v\) in the original order. If \(v\in e_j\) with \(j>b\), then \(v\in F_j\subseteq e_{p(j)}\). Following the original parent links to \(e_b\) shows that the edges containing \(v\) induce a subtree of \(\mathcal T_\ell\).

Root \(\mathcal T_\ell\) at \(e_{p(\ell+1)}\) and order its vertices by increasing distance from the root, breaking ties by the original indices. For a nonroot edge \(e\), let \(z\) be its unique vertex outside its new parent. The subtree property forces every edge containing \(z\) to lie in the subtree rooted at \(e\), so \(z\) is new in this order. The remaining vertices of \(e\) lie in its new parent, which occurs earlier.
\end{proof}

Let $T_\ell$ be the tight $r$-tree with edge set $\{e_1,\ldots,e_\ell\}$. Let $e_{j_1},\ldots,e_{j_\ell}$ be the tight ordering obtained in the proof of Claim~\ref{clm:hyper-rerooting}, and let $\{z_1\}=e_{j_1}\setminus Q$. For $2\le h\le\ell$, let $F'_h$ be the intersection of $e_{j_h}$ with its parent in the rerooted tree and let $\{z_h\}=e_{j_h}\setminus F'_h$. Then $F'_h\subseteq Q\cup\{z_1,\ldots,z_{h-1}\}$. For every $F\in\partial T_\ell$, we have
\[
    |\{1\le i<\ell:F_{i+1}=F\}|
    =|\{2\le h\le\ell:F'_h=F\}|
    =\deg_{T_\ell}(F)-1.
\]
Indeed, in either tight ordering, every edge containing $F$ except the first such edge intersects its parent in precisely $F$. For $2\le h\le\ell$, let $i_h$ be the label of the edge joining $e_{j_h}$ to its parent in the rerooted tree. Then $F_{i_h+1}=F'_h$, and $i_2,\ldots,i_\ell$ form a permutation of $1,\ldots,\ell-1$. In particular, $e_{j_h}=F_{i_h+1}\cup\{z_h\}$.

Define $f_{\ell,s}\colon S_{\ell,s}\to\mathcal P$ by $f_{\ell,s}(\pi,x)=\sigma$, where
\begin{equation}\label{eq:hyper-encoded-permutation}
    \sigma=(\phi(Q),A_\ell,\phi(z_1),A_{i_2},\phi(z_2),\ldots,A_{i_\ell},\phi(z_\ell),A_0).
\end{equation}
Since $U_\ell=Q\sqcup\{z_1,\ldots,z_\ell\}$ and each of the blocks $A_0,\ldots,A_\ell$ appears exactly once in $\sigma$, we have $\sigma\in\mathcal P$.

As in the proof of Claim~\ref{clm:graph-injection}, we show that $\sigma$ uniquely determines $(\pi,x)$ for fixed $\mathbf k$, $\ell$ and $s$. The first $r-1$ entries of $\sigma$ determine $\phi|_Q$. Since $A_\ell$ contains exactly $s$ neighbors of $\phi(Q)$ and $\phi(z_1)\in N_H(\phi(Q))$, the vertex $\phi(z_1)$ is the $(s+1)$-th neighbor of $\phi(Q)$ in $\sigma$. This determines both $\phi(z_1)$ and $A_\ell$.
For $2\le h\le\ell$, suppose that $\phi$ has been determined on $Q\cup\{z_1,\ldots,z_{h-1}\}$. Since $F_{i_h+1}\subseteq Q\cup\{z_1,\ldots,z_{h-1}\}$, we know $\phi(F_{i_h+1})$. The block $A_{i_h}$ contains exactly $k_{i_h}$ neighbors of $\phi(F_{i_h+1})$ and is immediately followed by $\phi(z_h)\in N_H(\phi(F_{i_h+1}))$. Thus $\phi(z_h)$ is the $(k_{i_h}+1)$-th neighbor of $\phi(F_{i_h+1})$ after $\phi(z_{h-1})$ in $\sigma$, which determines both $\phi(z_h)$ and $A_{i_h}$.
Finally, $A_0$ consists of all entries following $\phi(z_\ell)$ in $\sigma$. Hence $\phi$ and $A_0,\ldots,A_\ell$ are uniquely determined, and so are $\pi$ by \eqref{eq:hyper-original-permutation} and $x=\phi(y_1)$. This proves that the map $f_{\ell,s}\colon S_{\ell,s}\to\mathcal P$ defined by $f_{\ell,s}(\pi,x)=\sigma$, where $\sigma$ is given by \eqref{eq:hyper-encoded-permutation}, is injective. Hence
\begin{equation}\label{eq:hyper-S-bound}
    |S_{\ell,s}|\le |\mathcal P|=n!
    \qquad (1\le\ell<t,\ 0\le s\le k_\ell).
\end{equation}

By \eqref{eq:hyper-partition} and \eqref{eq:hyper-S-bound},
\[
    |\Omega|-|C_{\mathbf k}|
    =\sum_{\ell=1}^{t-1}\sum_{s=0}^{k_\ell}|S_{\ell,s}|
    \le n!\sum_{\ell=1}^{t-1}(k_\ell+1).
\]
By \eqref{eq:hyper-omega}, for every $\mathbf{k}$ we have
\begin{equation}\label{eq:hyper-C-lower}
 |C_{\mathbf{k}}|\geq n!\left(d-t+1-\sum_{i=1}^{t-1}k_i\right)_+.
\end{equation}

Fix $\phi\in\operatorname{Emb}(T,H)$. Let $u_1,\ldots,u_{r-1}$ be the vertices of $F_1$ in their prescribed order and let
\[
    \mathcal P_\phi=\bigl\{\pi=(v_1,\ldots,v_n)\in\mathcal P:
    v_i=\phi(u_i)\ (1\le i<r),\
    \phi(y_1)\prec_\pi\cdots\prec_\pi\phi(y_t)\bigr\}.
\]
By (i$'$)--(iv$'$), we have
\[
    \bigsqcup_{\mathbf k\in\NN^{t-1}}C_{\mathbf k,\phi}
    =\bigl\{(\pi,\phi(y_1)):\pi\in\mathcal P_\phi\bigr\}.
\]
Indeed, for each $\pi\in\mathcal P_\phi$, the vector $\mathbf k$ is uniquely determined by (iv$'$) with $\psi=\phi$. Consequently,
\[
    \sum_{\mathbf k}\card{C_{\mathbf k,\phi}}
    =\card{\mathcal P_\phi}
    =\binom{n-r+1}{t}(n-r+1-t)!
    =\frac{(n-r+1)!}{t!}.
\]
Summing over all $\phi\in\operatorname{Emb}(T,H)$, we obtain
\begin{equation}\label{eq:hyper-C-count}
    \sum_{\mathbf k}\card{C_{\mathbf k}}
    =\sum_{\phi\in\operatorname{Emb}(T,H)}
    \sum_{\mathbf k}\card{C_{\mathbf k,\phi}}
    =\frac{(n-r+1)!}{t!}N_H(T).
\end{equation}
Summing \eqref{eq:hyper-C-lower} over \(\mathbf k\) and using \eqref{eq:hyper-C-count}, we obtain
\[
    N_H(T)\frac{(n-r+1)!}{t!}
    =\sum_{\mathbf k}|C_{\mathbf k}|
    \ge n!\sum_{\mathbf k\in\NN^{t-1}}
        \pos{d-t+1-\sum_{i=1}^{t-1}k_i}
    =\frac{n!}{t!}L_t(d),
\]
where the last equality follows from Claim~\ref{clm:gap-sum}. Since \(n!/(n-r+1)!=(r-1)!\binom{n}{r-1}\), we conclude that \(N_H(T)\ge (r-1)!\binom{n}{r-1}L_t(d)\). The convexity argument in Section~\ref{subsec:graph-proof} also shows that \(L_t(d)\ge(d)_t\).

\subsection{A hypergraph example}
\label{subsec:hypergraph-example}
We conclude with a hypergraph example illustrating how to construct \(\sigma\) and recover \((\pi,x)\) from \((\sigma,\ell,s)\).

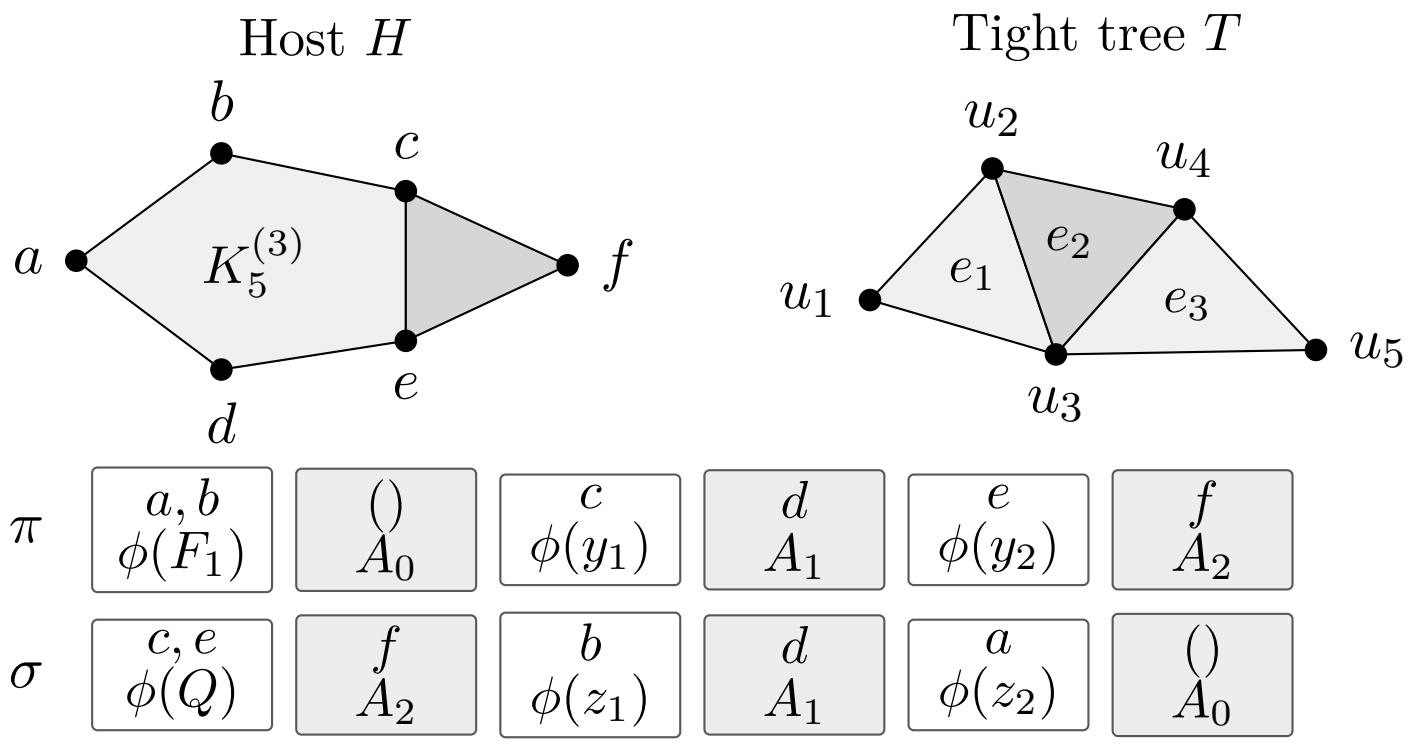
\begin{figure}[htbp]
\centering
\begin{tikzpicture}[
  vertex/.style={circle,fill=black,inner sep=1.5pt},
  entry/.style={draw=black!65,rounded corners=1pt,minimum width=1.19cm,minimum height=.66cm,align=center,inner sep=2pt,font=\small},
  block/.style={entry,fill=black!7},
  heading/.style={font=\small}
]
  \node[heading] at (2.43,4.22) {Host \(H\)};
  \coordinate (ha) at (.78,2.74);
  \coordinate (hb) at (1.74,3.45);
  \coordinate (hc) at (2.96,3.20);
  \coordinate (hd) at (1.74,2.02);
  \coordinate (he) at (2.96,2.21);
  \coordinate (hf) at (4.03,2.71);
  \draw[fill=black!6] (ha)--(hb)--(hc)--(he)--(hd)--cycle;
  \draw[fill=black!16] (hc)--(he)--(hf)--cycle;
  \foreach \v/\position in {a/left,b/above,c/above,d/below,e/below,f/right}
    \node[vertex,label={\position:$\v$}] at (h\v) {};
  \node[heading] at (1.96,2.73) {$K_5^{(3)}$};
  \node[heading] at (7.53,4.22) {Tight tree \(T\)};
  \coordinate (u1) at (6.03,2.48);
  \coordinate (u2) at (6.84,3.35);
  \coordinate (u3) at (7.26,2.12);
  \coordinate (u4) at (8.11,3.08);
  \coordinate (u5) at (8.98,2.15);
  \draw[fill=black!6] (u1)--(u2)--(u3)--cycle;
  \draw[fill=black!16] (u2)--(u3)--(u4)--cycle;
  \draw[fill=black!6] (u3)--(u4)--(u5)--cycle;
  \foreach \i/\position in {1/left,2/above,3/below,4/above,5/right}
    \node[vertex,label={\position:$u_{\i}$}] at (u\i) {};
  \node[heading] at (6.71,2.65) {$e_1$};
  \node[heading] at (7.35,2.86) {$e_2$};
  \node[heading] at (8.13,2.45) {$e_3$};
  \node at (.45,.96) {$\pi$};
  \node[entry] at (1.48,.96) {$a,b$\\[-2pt]$\phi(F_1)$};
  \node[block] at (2.83,.96) {$()$\\[-2pt]$A_0$};
  \node[entry] at (4.18,.96) {$c$\\[-2pt]$\phi(y_1)$};
  \node[block] at (5.53,.96) {$d$\\[-2pt]$A_1$};
  \node[entry] at (6.88,.96) {$e$\\[-2pt]$\phi(y_2)$};
  \node[block] at (8.23,.96) {$f$\\[-2pt]$A_2$};
  \node at (.45,0) {$\sigma$};
  \node[entry] at (1.48,0) {$c,e$\\[-2pt]$\phi(Q)$};
  \node[block] at (2.83,0) {$f$\\[-2pt]$A_2$};
  \node[entry] at (4.18,0) {$b$\\[-2pt]$\phi(z_1)$};
  \node[block] at (5.53,0) {$d$\\[-2pt]$A_1$};
  \node[entry] at (6.88,0) {$a$\\[-2pt]$\phi(z_2)$};
  \node[block] at (8.23,0) {$()$\\[-2pt]$A_0$};
\end{tikzpicture}
\caption{The hypergraph example.}
\label{fig:hypergraph-example}
\end{figure}

Let \(H\) be the \(3\)-graph obtained by adding the edge \(\{c,e,f\}\) to the complete \(3\)-graph on \(\{a,b,c,d,e\}\). Thus \(H\) has \(11\) edges and average \(2\)-degree \(3\cdot 11/\binom{6}{2}=11/5\). Let \(T\) be the tight \(3\)-tree with edges \(e_1=\{u_1,u_2,u_3\}\), \(e_2=\{u_2,u_3,u_4\}\), and \(e_3=\{u_3,u_4,u_5\}\) in that order, with \(p(2)=1\) and \(p(3)=2\). Take \(F_1=\{u_1,u_2\}\), \(F_2=\{u_2,u_3\}\), and \(F_3=\{u_3,u_4\}\). Order \(V(T)\) by increasing index. Thus \((y_1,y_2,y_3)=(u_3,u_4,u_5)\). Figure~\ref{fig:hypergraph-example} shows \(H\), \(T\), and the two permutations.

\noindent\textbf{From \((\pi,x)\) to \((\sigma,\ell,s)\).} Fix \(\mathbf{k}=(1,1)\), \(\pi=(a,b,c,d,e,f)\), and \(x=c\). The partial embedding \(\phi=\phi_{\mathbf{k},\pi,x}\) has \(\phi(u_1)=a\), \(\phi(u_2)=b\), and \(\phi(u_3)=c\). The neighbors of \(\{b,c\}\) after \(c\) are \(d,e\) in that order. Since \(k_1=1\), the second neighbor gives \(\phi(u_4)=e\). The only entry after \(e\) is \(f\), and \(\{c,e,f\}\) is an edge. The second neighbor required for \(e_3\) is absent. Thus \((\pi,x)\in S_{2,1}\) and \((\ell,s)=(2,1)\), with \(A_0=()\), \(A_1=(d)\), and \(A_2=(f)\). Reroot at \(e_2\), using \(Q=F_3=\{u_3,u_4\}\). The order is \(e_2,e_1\), giving \(z_1=u_2\), \(z_2=u_1\), and link label \(i_2=1\) for \(e_1\). We obtain \(\sigma=(\phi(Q),A_2,\phi(z_1),A_1,\phi(z_2),A_0)=(c,e,f,b,d,a)\).

\medskip

\noindent\textbf{From \((\sigma,\ell,s)\) to \((\pi,x)\).} With \(\mathbf{k}=(1,1)\) fixed, start from \(\sigma=(c,e,f,b,d,a)\) and \((\ell,s)=(2,1)\). The ordered prefix \((c,e)\) gives \(\phi(u_3)=c\) and \(\phi(u_4)=e\). After the prefix the first two neighbors of \(\{c,e\}\) are \(f,b\). Thus \(\phi(u_2)=b\) and \(A_2=(f)\). The intersection between \(e_1\) and its new parent \(e_2\) is \(F_2=\{u_2,u_3\}\), whose image is \(\{b,c\}\). The link label is \(i_2=1\), so we take the \((k_1+1)\)st neighbor of \(\{b,c\}\) after \(b\). The neighbors there are \(d,a\) in that order, and the second is \(a\). This gives \(\phi(u_1)=a\), \(A_1=(d)\), and \(A_0=()\). Restoring the original order recovers \(\pi=(a,b,c,d,e,f)\) and \(x=\phi(y_1)=c\).

\section{Concluding remark}\label{sec:concluding-remark}

The proof of Theorem~\ref{thm:main} in fact yields a stronger bound in terms of the shadow of $H$. Let $T$ be a tight $r$-tree with $t$ edges and let $H$ be an $n$-vertex $r$-graph with at least one edge. Write $D=r|E(H)|/|\partial H|$ for the average degree of the members of $\partial H$. If $D\ge t-1$, then
\begin{equation}\label{eq:shadow-count}
    N_H(T)\ge (r-1)!|\partial H|L_t(D)\ge (r-1)!|\partial H|(D)_t.
\end{equation}

For $r=2$, this follows from Theorem~\ref{thm:main} by deleting the isolated vertices of $H$. Suppose that $r\ge3$. The cases $t=1$ and $D=t-1$ are immediate, so we may assume that $t\ge2$ and $D>t-1$. Since $D\le n-r+1$, we have $n\ge t+r-1$.

Using the notation of Section~\ref{sec:hypergraphs}, observe that the first $r-1$ entries of $\sigma$ in \eqref{eq:hyper-encoded-permutation} form the set $\phi(Q)$. Since $Q=F_{\ell+1}\subseteq e_{p(\ell+1)}$ and $p(\ell+1)\le\ell$, we have $\phi(Q)\in\partial H$. Thus the image of $f_{\ell,s}$ is contained in the set of permutations whose first $r-1$ entries form a member of $\partial H$. Consequently, \eqref{eq:hyper-S-bound} can be strengthened to
\begin{equation}\label{eq:shadow-S-bound}
    |S_{\ell,s}|\le (r-1)!|\partial H|(n-r+1)!.
\end{equation}
Since $|\Omega|=r!|E(H)|(n-r+1)!=D(r-1)!|\partial H|(n-r+1)!$, it follows from \eqref{eq:hyper-partition} and \eqref{eq:shadow-S-bound} that
\[
    |C_{\mathbf k}|\ge (r-1)!|\partial H|(n-r+1)!
    \pos{D-t+1-\sum_{i=1}^{t-1}k_i}.
\]
Summing over $\mathbf k$ and applying \eqref{eq:hyper-C-count} and Claim~\ref{clm:gap-sum} gives \eqref{eq:shadow-count}.

To see that \eqref{eq:shadow-count} strengthens Theorem~\ref{thm:main}, note that $L_t(x)/x$ is nondecreasing for $x>t-1$ by the convexity of $L_t$ and the fact that $L_t(t-1)=0$. Since $D\ge d$ and $D|\partial H|=d\binom{n}{r-1}$, we have $|\partial H|L_t(D)\ge\binom{n}{r-1}L_t(d)$ whenever $d\ge t-1$. Moreover, \eqref{eq:shadow-count} immediately implies the shadow bound of Mubayi and Verstra\"ete in Theorem~\ref{thm:kalai}. After the first version of this paper appeared, we learned that Shevtsov~\cite{shevtsov} had independently obtained \eqref{eq:shadow-count}. Our proof is entirely different and relies on a direct counting argument.

\section*{Acknowledgment}
Peiru Kuang is supported by Shanghai
Institute for Mathematics and Interdisciplinary Sciences, SIMIS-ID-26-AMS-003. Yan Wang is supported by the National Key R\&D Program of China under Grant No.~2022YFA1006400 and the National Natural Science Foundation of China under Grant No.~12571376. 
Dhruv Mubayi is supported by National Science Foundation grant DMS-2552740 and a Simons Collaboration grant.
This work was carried out during Dhruv Mubayi's visit to Shanghai Jiao Tong University.

\section*{AI Declaration}

The permutation method used in this paper builds on OpenAI's proof of the Erd\H{o}s--S\'os conjecture, and the definition of $C_{\mathbf{k}}$ is inspired by the second author and Verstra\"ete's proof of Kalai's conjecture. We obtained our main result through discussions with AI. We substantially simplified the proof proposed by AI and developed a purely counting argument. The manuscript was written and revised entirely by the authors, with AI used only for a final check of the manuscript.

\Needspace{9\baselineskip}

\end{document}